\documentclass[11pt]{article}

\usepackage{packages}
\usepackage{theorems}
\usepackage{notation}
\usepackage{comment} 
\newlist{caseanalysis}{enumerate}{4}
\setlist[caseanalysis]{ label*=Case \arabic*.,
                        ref=\arabic*,
                        align=left,
                        listparindent=\parindent,
                        parsep=\parskip,
                        font=\normalfont\textit,
                        leftmargin=8pt, 
                        labelwidth=0pt,
                        itemindent=.4em,
                        itemsep=3mm,
                        labelsep=.4em,
                        partopsep=0pt, 
                        }

\hypersetup{pdftitle = {On the non-downward monotonicity of k-leaf-connectedness}}
\tikzset{
    tree vertex/.style = {circle, fill = black, inner sep = 1.4pt},
    tree edge/.style = {draw = black, line width = 0.55pt},
    deleted edge/.style = {draw = red!70!black, line width = 1.1pt},
    available edge/.style = {
        draw = blue!65!black,
        densely dashed,
        line width = 0.9pt
    },
    added edge/.style = {draw = blue!65!black, line width = 1.1pt}
}

\title{On the non-downward monotonicity \\ of $k$-leaf-connectedness and related results}
\author{Gabriel de Azevedo\footnote{Cornell University. Email: gm587@cornell.edu}
\qquad  Lucas Colucci\footnote{Universidade de São Paulo. Email: lcolucci@ime.usp.br} \qquad
Yoshiko Wakabayashi\footnote{Universidade de São Paulo. Email: yw@ime.usp.br}
}
\usepackage{color-edits}
\addauthor{g}{blue}

\begin{document}
\maketitle

\begin{abstract}

A graph is \emph{$k$-leaf-connected} if every set of $k$ vertices is the leaf set of a spanning tree. This concept, introduced by U.S.R. Murty, generalizes the concept of Hamilton-connectedness, which is equivalent to $2$-leaf-connectedness.  Since the first paper on this topic, the question of whether every $k$-leaf-connected graph with $k\geq 3$ is $(k-1)$-leaf-connected has remained open.  We answer this question negatively, not only for a specific value of $k$, but we show that for every $k \geq 3$ there is a  $k$-leaf-connected graph that is not $(k - 1)$-leaf-connected.
For $k = 3$, our smallest example has $20$ vertices.

We also introduce the closely related concept of \emph{weak $k$-leaf-connectedness}, which requires that, for each set $S$ of $k - 1$ vertices of a graph $G$, there exists a spanning tree in $G$ with exactly~$k$ leaves whose leaf set contains $S$.
We show that every $k$-leaf-connected graph is weakly $(k - 1)$-leaf-connected for every $k \geq 3$.  In particular, this means that every $3$-leaf-connected graph is homogeneously traceable.  
We also present other results that relate $k$-leaf-connectedness and traceability of a graph.
\end{abstract}

\section{Introduction}\label{sec:intro}

For an integer $k\geq 2$, a graph $G$ of order $n\geq k+1$ is \emph{$k$-leaf-connected} if every set of $k$ vertices is the leaf set of a spanning tree of~$G$.  We also say that such a graph $G$ has \emph{property $\Pleaf{k}$}. When $k=2$, the desired spanning tree is a Hamiltonian path connecting the two prescribed vertices. Thus, property $\Pleaf{2}$ is equivalent to Hamilton-connectedness, and $\Pleaf{k}$ is a natural generalization for $k\geq 3$. 
This concept was introduced by U.S.R. Murty in the early eighties during a visit to Brazil, when he encouraged Gurgel and Wakabayashi~\cite{GurgelW86} to study this topic.
Subsequent works include results on random graphs obtained by {\L}uczak~\cite{Luczak88}, connections with Hamiltonian properties in restricted graph classes by Shepherd~\cite{Shepherd91}, and conditions based on graph parameters such as degree sums~\cite{EgawaMYY08}.
More recent studies focus on Fan-type conditions~\cite{MaezawaMM21}, as well as some topological graph invariants~\cite{MA20231}. 
A recent survey by \citet{SuEtAl26} gives an account of many results that have appeared in the literature related to this topic.

In a study on the property $\Pleaf{k}$ of a graph, a very natural question concerns the relation between the properties $\Pleaf{k}$ and $\Pleaf{k-1}$.  Gurgel and Wakabayashi~\cite{GurgelW86} gave a partial result on this relation, as we state below. In 1991, Shepherd~\cite{Shepherd91} proved that for CN-free graphs it is true that $\Pleaf{k}$ implies $\Pleaf{k-1}$, and conjectured that such a relation holds for every graph. Except for this result, this conjecture remained unsolved for many years. In this work we show that this conjecture is not true.

The following result, proved by Gurgel and Wakabayashi~\cite{GurgelW86}, was the starting point of our attempt to establish whether $\Pleaf{k}$ implies $\Pleaf{k-1}$.

\begin{quote}
  \emph{For $k \geq 3$, a graph of order $n$ with property $\Pleaf{k}$ has property $\Pleaf{k - 1}$ if at least $k$ vertices have degree greater than $n - k$.}
\end{quote}

We started considering the case $k = 3$. By the result above, if a graph $G$ of order $n$ has property $\Pleaf{3}$, a sufficient condition for $G$ to have property $\Pleaf{2}$ is that \emph{at least $3$ vertices of $G$ have degree greater than $n-3$}.
This requirement led us to ask what would happen if we constructed a graph with property $\Pleaf{3}$ and with \emph{at most two vertices of degree greater than $n - 3$}.

After trying many constructions, we noted that a hypotraceable graph $H$ with two additional universal vertices would give us a graph with property $\Pleaf{3}$.
Not only that, the non-traceability of $H$ implied that the resulting graph does not have property $\Pleaf{2}$. 
In this way, we found that the class of graphs $G = H \join K_2$, defined as the join of a hypotraceable graph $H$ with $K_2$, shows that property $\Pleaf{3}$ is not downward monotone; see \cref{thm:hypotraceable_construction}.

We then extended the construction for $k=3$ based on hypotraceable graphs and obtained graphs with property $\Pleaf{k}$ and without $\Pleaf{k-1}$ for all $k\geq 3$. For that, we consider the concept of \emph{$k$-leaf-criticality} of a graph $H$, which is related to the minimum number of leaves of a spanning tree in $H$ and in $H-v$, for every $v \in V(H)$.
Interestingly, this concept, introduced by \citet{Wiener17} in 2017, generalizes hypotraceability and coincides with it when $k = 3$.
This construction leads to a family of graphs with property $\Pleaf{k}$ but not $\Pleaf{k - 1}$ of order $18(k - 1)$; see \cref{thm:tight_counterexamples}.
We later refine the construction by taking a different graph $H$ that is subcubic and bridgeless and joining it with $K_{k-1}$ to obtain a family of graphs $G$ with property $\Pleaf{k}$ but not $\Pleaf{k - 1}$ of order $10(k - 1)$.

All the general examples that we constructed show that the requirement ``\emph{at least $k$ vertices with degree greater than $n-k$}'' is tight.  For all $k\geq 3$, the examples have precisely $k-1$ vertices with degree greater than $n-k$. They also have the minimum connectivity implied by the property $\Pleaf{k}$: they are $(k+1)$-connected but not $(k + 2)$-connected. We discuss this in more detail later.

We introduce in this work the concept of \emph{weak $k$-leaf-connectedness}, which can be seen as a natural weakening of $k$-leaf-connectedness: now for every set $S$ of $k - 1$ vertices, we require the graph to have a spanning tree with exactly $k$ leaves whose leaf set contains~$S$.  In this notion, an additional freedom is given by prescribing all but one of the $k$ leaves. We denote this property by \emph{$\Wleaf{k}$}.
We show that it is not downward monotone either, but we prove that $\Pleaf{k} \Rightarrow \Wleaf{k - 1}$ for every $k \geq 3$; see \cref{thm:strong_to_lower_weak,prop:weak_not_downward}. For $k = 3$, this means that every $3$-leaf-connected graph is homogeneously traceable (every vertex is the endpoint of a Hamiltonian path). In the other direction, for $k \geq 2$, we show that $\Pleaf{k} \Rightarrow \Wleaf{k + 1}$ for graphs of order $n \geq k + 2$; see \cref{prop:strong_to_higher_weak}.

We next address the question on the minimum number of leaves of a spanning tree in a $k$-leaf-connected graph.   
We show that, for $k \geq 3$, every graph with property~$\Pleaf{k}$ has a spanning tree with at most $\lceil k/2 \rceil$ leaves; see \cref{thm:min_leaf_bound}. 
Thus every graph with property $\Pleaf{4}$ is traceable.
Combining our results with a theorem of \citet{KaiserV12}, we show that every claw-free graph with property $\Pleaf{k}$ is traceable for $k \geq 2$ (see~\cref{prop:claw_free_traceable}).

Before closing this section, we mention that the property $\Pleaf{k}$ is not an upward monotone property.
To see examples of graphs with property $\Pleaf{k}$ and without $\Pleaf{k+1}$, the reader is referred to \cite{GurgelW86}.
In this work, for $k = 2$ and all $n \geq 4$, the authors mention and exhibit a sparsest possible $n$-vertex Hamilton-connected graph $M_n$, constructed by \citet{Moon65}.
For $n$ even, $M_n$ is cubic; otherwise $M_n$ has one vertex of degree~4 and $n - 1$ vertices of degree~3.
Thus, for $n \geq 5$, $M_n$ does not have property $\Pleaf{3}$.
In this same work, for each pair $(k,n)$ with $3 \leq k < n - 2$, the authors also mention a graph $H_{k+1,n}$, constructed by \citet{Harary62}, which is $(k+1)$-connected and has $\lceil(k+1)n/2\rceil$ edges, and prove that $H_{k+1,n}$ has property $\Pleaf{k}$.
Since $H_{k+1,n}$ has vertices of degree $k + 1$, it follows that it does not have property $\Pleaf{k+1}$.

The remainder of the work is organized as follows. 
In \cref{sec:prelim}, we provide some definitions and establish the notation used in this work.
In \cref{sec:P3-P2}, we treat the case $k = 3$ and construct $3$-leaf-connected graphs that are not Hamilton-connected.
We extend this construction to $k \geq 3$ in \cref{sec:Pk-without-Pk-1} and show that the examples are tight regarding degree and connectivity requirements.
In \cref{sec:Weak-k-leaf-conn}, we introduce weak $k$-leaf-connectedness and study its relation to $k$-leaf-connectedness. 
Finally, in \cref{sec:hamiltonicity-traceability}, we study Hamiltonicity and traceability in $k$-leaf-connected graphs.
In the Appendix, we use Moon graphs to construct a family of graphs with property $\Pleaf{k}$ but without property $\Pleaf{k-1}$.

\section{Preliminaries}\label{sec:prelim}  

All graphs in this work are finite, simple, and undirected. For some basic concepts not defined here, see the book by Bondy and Murty~\cite{BondyM08}.
For a graph $G$, we write $V(G)$ and $E(G)$ for its vertex and edge sets, and say that $\card{V(G)}$ is its \emph{order}. 
If $X \subseteq V(G)$, then $G - X$ is the subgraph induced by $V(G) \setminus X$; we abbreviate $G - \set{v}$ to $G - v$. For a subgraph $F$ of $G$, an edge $e \in E(F)$ and an edge $uv \in E(G) \setminus E(F)$, we denote by $F - e$ the subgraph obtained from $F$ by deleting the edge~$e$, and by $F + uv$ the graph
with edge set $E(F)\cup \{uv\}$ and vertex set $V(F)\cup \{u,v\}$.
The \emph{neighborhood} of a vertex $v$ in~$G$ is denoted by~$N_G(v)$, and its \emph{degree} is $d_G(v) \coloneqq \card{N_G(v)}$. A vertex $v$ is \emph{universal} if $v$ is adjacent to every other vertex of the graph.
The \emph{minimum degree of $G$} is denoted by $\delta(G)$.

In this text, most of the constructions of new graphs
are based on the join of two vertex-disjoint graphs $H$ and $H'$. The \emph{join} $H\join H'$ is the graph obtained from the disjoint union of $H$ and $H'$ by adding every edge with one endpoint in $V(H)$ and the other in $V(H')$.

For $k \geq 2$, a graph $G$ is \emph{$k$-connected} if it has at least $k + 1$ vertices and $G - X$ is connected for every set $X \subseteq V(G)$ with $\card{X} < k$. A \emph{$1$-connected graph} is a connected graph. The \emph{connectivity of~$G$}, defined as the largest $k$ for which $G$ is $k$-connected, is denoted by $\kappa(G)$.

A graph $G$ is \emph{Hamiltonian} (resp. \emph{traceable}) if it has a Hamiltonian cycle (resp. path).  A graph $G$ is \emph{hypohamiltonian} (resp. \emph{hypotraceable}) if $G$ is not Hamiltonian (resp. traceable) but $G - v$ is Hamiltonian  (resp. traceable) for every $v \in V(G)$.

A graph $G$ is \emph{Hamilton-connected} if every two distinct vertices of $G$ are the endpoints of a Hamiltonian path in~$G$;
and $G$ is \emph{homogeneously traceable} if every vertex in $G$ is an endpoint of a Hamiltonian path in~$G$. 


For a tree $T$, let $L(T) \coloneqq \set{v \in V(T): d_T(v) = 1}$ denote the \emph{leaf set of $T$}. A vertex $v$ in $T$ with $d_T(v) \geq 3$ is a \emph{branching vertex} of $T$.  For a connected graph $G$, its \emph{minimum leaf number} is
\begin{equation*}
    \lambda(G) = \begin{cases}
        1, & \text{if } G \text{ is Hamiltonian}; \\
        \min\set{\card{L(T)}: T \text{ is a spanning tree of } G},
            & \text{if } G \text{ is not Hamiltonian}.
    \end{cases}
\end{equation*}

For $k \geq 2$, a connected graph $H$ is \emph{$k$-leaf-critical} if 
\begin{equation*}
    \lambda(H) = k \quad \text{ and } \quad \lambda(H - v) = k - 1 \quad\text{for every }v \in V(H).
\end{equation*}

This concept was introduced by Wiener~\cite{Wiener17} as a generalization of hypohamiltonian and hypotraceable graphs.
Note that a $2$-leaf-critical (resp. $3$-leaf-critical) graph is a hypohamiltonian (resp. hypotraceable) graph.

Let $G$  be a graph of order $n$, and let $2 \leq k < n$.
The graph $G$ is \emph{$k$-leaf-connected} if, for every $k$-element set $S \subseteq V(G)$, there is a spanning tree $T$ in $G$ with $L(T) = S$. In this case, we also say that $G$ has \emph{property $\Pleaf{k}$}.
For $k = 2$, this is equivalent to being Hamilton-connected.
Under the same assumptions, $G$ is \emph{weakly $k$-leaf-connected} if, for every $\paren{k - 1}$-element set $S \subseteq V(G)$, there is a spanning tree $T$ in  $G$ with exactly $k$ leaves such that $S \subseteq L(T)$. Analogously, we also say  that $G$ has \emph{property $\Wleaf{k}$}.
Thus, a graph with property $\Wleaf{2}$ is a homogeneously traceable graph.

The next lemma states some basic properties of a graph with property $\Pleaf{k}$ that are used in this work (see~\cite{GurgelW86}). 

\begin{lemma}
    \label{lem:basic_properties}
    Let $k \geq 2$, and let $G$ be a graph of order $n$ with property $\Pleaf{k}$. If $n = k + 1$, then $G$ is complete. If $n \geq k + 2$, then $G$ is $(k + 1)$-connected and $\delta(G) \geq k + 1$.
\end{lemma}


\section{Graphs With Property \texorpdfstring{$\Pleaf{3}$}{P(3)} and Without Property \texorpdfstring{$\Pleaf{2}$}{P(2)}} \label{sec:P3-P2}

In the first paper on $k$-leaf-connectedness, \citet{GurgelW86} stated in a remark (on page~3) that they did not know whether the property $\Pleaf{k}$ implies $\Pleaf{k-1}$ in a graph~$G$ when $3\leq k < \card{V(G)}/2$. (For $k\geq \card{V(G)}/2$, this result was proved to hold.)

The smallest open case was $k = 3$, and the question was whether the implication $\Pleaf{3} \Rightarrow \Pleaf{2}$ holds.
This question and the more general one remained without an answer. After unsuccessful attempts to prove that $\Pleaf{3} \Rightarrow \Pleaf{2}$, we decided to look for graphs with property $\Pleaf{3}$ but without $\Pleaf{2}$, and we found a family of such graphs.

The family of graphs that we found consists of joins of hypotraceable graphs with the complete graph~$K_2$.
A hypotraceable graph $H$ has no Hamiltonian path (it is not traceable), but after any vertex $v$ is deleted from it, the resulting graph $H-v$ has a Hamiltonian path. These Hamiltonian paths in
$H-v$ give rise to Hamiltonian paths in $(H-v) \join K_2$, which help show that $H \join K_2$  has property $\Pleaf{3}$. On the other hand, we want  $H \join K_2$ \emph{not to have property} $\Pleaf{2}$. Would that be possible?
We show that the answer is yes. In the next lemma we show that the traceability of a graph $H$ is closely related to the Hamilton-connectedness of the graph obtained by joining $H$ with a $K_2$, precisely in the sense stated below. 

\begin{lemma}
    \label{lem:traceable_join}
    A graph $H$ is traceable if and only if $H \join K_2$ is Hamilton-connected.
\end{lemma}

\begin{proof}
    Let $x$ and $y$ be the vertices of $K_2$.
    Suppose first that $H$ is traceable, and let $(v_1, v_2, \ldots, v_m)$ be a Hamiltonian path of $H$.
  We distinguish three cases according to the locations of the prescribed endpoints. 

  \begin{caseanalysis}  
   \item If the prescribed endpoints are $x$ and $y$, take the path
    \begin{equation*}
        (x, v_1, v_2, \ldots, v_m, y).
    \end{equation*}

  \item  If one of the endpoints is $x$ or $y$, by symmetry, we may assume it is $x$.
  Suppose $v_i$ is the other endpoint. If $i\in\{1,m\}$, the result is immediate; if $1<i<m$, take the path 
    \begin{equation*}
        (x, v_{i - 1}, v_{i - 2}, \ldots, v_1, y, v_m, v_{m - 1}, \ldots, v_i).
    \end{equation*}
  
  \item If the prescribed endpoints are $v_i$ and $v_j$, suppose $i< j$. If $j=i+1$, the result is immediate;
  if $j> i+1$, take the path
    \begin{equation*}
        (v_i, v_{i - 1}, v_{i - 2}, \ldots, v_1, x, v_{i + 1}, v_{i + 2}, \ldots, v_{j - 1}, y, v_m, v_{m - 1}, \ldots, v_j).
    \end{equation*}
  \end{caseanalysis}
   Thus, $H \join K_2$ is Hamilton-connected.

    Conversely, if $H \join K_2$ is Hamilton-connected, it has a Hamiltonian $x$--$y$ path.
    Deleting the endpoints $x$ and $y$ of this path, we obtain a Hamiltonian path of $H$, so $H$ is traceable.
\end{proof}

The following two immediate properties of a hypotraceable graph will be useful.

\begin{lemma}
    \label{lem:hypotraceable_degree}
    Every hypotraceable graph is $2$-connected and has minimum degree at least~$3$.
\end{lemma}

\begin{theorem} 
\label{thm:hypotraceable_construction}
    If $H$ is a hypotraceable graph,  then $H \join K_2$ has property $\Pleaf{3}$ but not $\Pleaf{2}$.
\end{theorem}

\begin{proof}
Let $G \coloneqq H \join K_2$, and let $x$ and $y$ be the vertices of $K_2$.
  Since $H$ is not traceable, by \cref{lem:traceable_join} we conclude
  that $G$ does not have property $\Pleaf{2}$.  Let us prove now that
  $G$ has property $\Pleaf{3}$. For that, let $S=\set{a,b,c}$ be an arbitrary set
  of 3~prescribed vertices in $G$, and assume $a$ is a vertex of $H$.
    
     Hypotraceability of $H$  implies that  $H - a$ is traceable. By~\Cref{lem:traceable_join},
     we conclude that $(H - a) \join K_2$ has property $\Pleaf{2}$.  But $(H - a) \join K_2 =   G - a$.
     Thus, $G-a$ has property $\Pleaf{2}$. 
     
     Now consider the vertices $b$ and $c$ in $S \setminus \set{a}$. 
     Let $P$ be a Hamiltonian $b$--$c$ path of $G - a$. To construct a spanning tree $T$ in $G$ with $L(T) = \set{a,b,c}$,
     we prove that the vertex $a$ can be attached to an internal vertex $z$ of $P$.
     If $\set{b, c} = \set{x, y}$, then by \cref{lem:hypotraceable_degree} there exists a vertex $z$ in $H - a$ that is adjacent to~$a$. If $\set{b, c} \neq \set{x, y}$, at least one of the
     vertices $x$ or $y$ is an internal vertex of $P$; assume it is $x$. Take $z := x$.
     In both cases, $T:= P + az$ is a spanning tree of $G$ with $L(T) = \set{a,b,c}$. Thus, $G$ has property $\Pleaf{3}$. 
\end{proof}

\textbf{Remark.} We observe that the converse of \cref{thm:hypotraceable_construction} does not hold (see Appendix A).

\smallskip

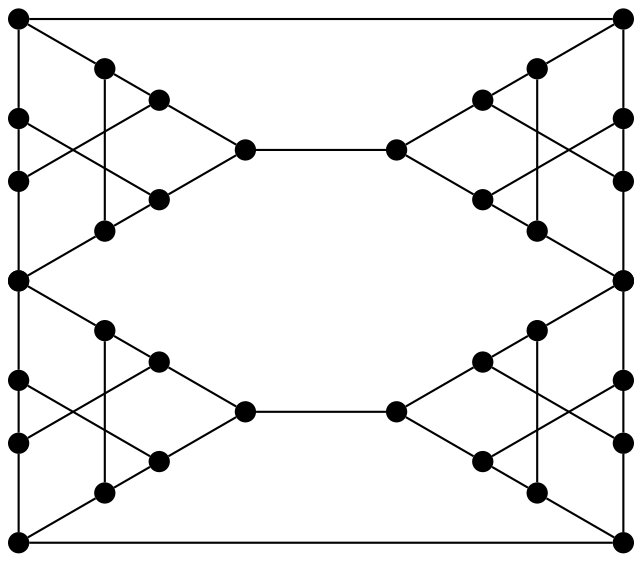
\begin{figure}[H]
    \centering
    \begin{tikzpicture}[font = \small]

    \def\r{1}
    \def\porcent{0.38}
    \def\thickness{}

    \node [dot] (a) at (120:\r) {};
    \node [dot] (b) at (0:\r) {};
    \node [dot] (c) at (240:\r) {};

    \node [dot] (ab1) at ($(a)!\porcent!(b)$) {};
    \node [dot] (ab2) at ($(b)!\porcent!(a)$) {};

    \node [dot] (ac1) at ($(a)!\porcent!(c)$) {};
    \node [dot] (ac2) at ($(c)!\porcent!(a)$) {};

    \node [dot] (bc1) at ($(b)!\porcent!(c)$) {};
    \node [dot] (bc2) at ($(c)!\porcent!(b)$) {};

    \draw [\thickness] (a) -- (ab1) -- (ab2) -- (b);
    \draw [\thickness] (a) -- (ac1) -- (ac2) -- (c);
    \draw [\thickness] (b) -- (bc1) -- (bc2) -- (c);

    \draw [\thickness] (ab1) -- (bc2);
    \draw [\thickness] (ac1) -- (bc1);
    \draw [\thickness] (ab2) -- (ac2);

    \coordinate (up) at ($(a)+(60:\r)$);

    \node [dot] (a-up) at ($(up)+(120:\r)$)  {};
    \node [dot] (b-up) at ($(up)+(0:\r)$) {};
    \node [dot] (c-up) at ($(up)+(240:\r)$) {};

    \node [dot] (ab1-up) at ($(a-up)!\porcent!(b-up)$) {};
    \node [dot] (ab2-up) at ($(b-up)!\porcent!(a-up)$) {};

    \node [dot] (ac1-up) at ($(a-up)!\porcent!(c-up)$) {};
    \node [dot] (ac2-up) at ($(c-up)!\porcent!(a-up)$) {};

    \node [dot] (bc1-up) at ($(b-up)!\porcent!(c-up)$) {};
    \node [dot] (bc2-up) at ($(c-up)!\porcent!(b-up)$) {};

    \draw [\thickness] (a-up) -- (ab1-up) -- (ab2-up) -- (b-up);
    \draw [\thickness] (a-up) -- (ac1-up) -- (ac2-up) -- (c-up);
    \draw [\thickness] (b-up) -- (bc1-up) -- (bc2-up) -- (c-up);

    \draw [\thickness] (ab1-up) -- (bc2-up);
    \draw [\thickness] (ac1-up) -- (bc1-up);
    \draw [\thickness] (ab2-up) -- (ac2-up);

    \coordinate (right) at ($(0:3*\r)$);

    \node [dot] (a-right) at ($(right)+(60:\r)$)  {};
    \node [dot] (b-right) at ($(right)+(180:\r)$) {};
    \node [dot] (c-right) at ($(right)+(-60:\r)$) {};

    \node [dot] (ab1-right) at ($(a-right)!\porcent!(b-right)$) {};
    \node [dot] (ab2-right) at ($(b-right)!\porcent!(a-right)$) {};

    \node [dot] (ac1-right) at ($(a-right)!\porcent!(c-right)$) {};
    \node [dot] (ac2-right) at ($(c-right)!\porcent!(a-right)$) {};

    \node [dot] (bc1-right) at ($(b-right)!\porcent!(c-right)$) {};
    \node [dot] (bc2-right) at ($(c-right)!\porcent!(b-right)$) {};

    \draw [\thickness] (a-right) -- (ab1-right) -- (ab2-right) -- (b-right);
    \draw [\thickness] (a-right) -- (ac1-right) -- (ac2-right) -- (c-right);
    \draw [\thickness] (b-right) -- (bc1-right) -- (bc2-right) -- (c-right);

    \draw [\thickness] (ab1-right) -- (bc2-right);
    \draw [\thickness] (ac1-right) -- (bc1-right);
    \draw [\thickness] (ab2-right) -- (ac2-right);

    \coordinate (right-up) at ($(a-right)+(120:\r)$);

    \node [dot] (a-right-up) at ($(right-up)+(60:\r)$)  {};
    \node [dot] (b-right-up) at ($(right-up)+(180:\r)$) {};
    \node [dot] (c-right-up) at ($(right-up)+(-60:\r)$) {};

    \node [dot] (ab1-right-up) at ($(a-right-up)!\porcent!(b-right-up)$) {};
    \node [dot] (ab2-right-up) at ($(b-right-up)!\porcent!(a-right-up)$) {};

    \node [dot] (ac1-right-up) at ($(a-right-up)!\porcent!(c-right-up)$) {};
    \node [dot] (ac2-right-up) at ($(c-right-up)!\porcent!(a-right-up)$) {};

    \node [dot] (bc1-right-up) at ($(b-right-up)!\porcent!(c-right-up)$) {};
    \node [dot] (bc2-right-up) at ($(c-right-up)!\porcent!(b-right-up)$) {};

    \draw [\thickness] (a-right-up) -- (ab1-right-up) -- (ab2-right-up) -- (b-right-up);
    \draw [\thickness] (a-right-up) -- (ac1-right-up) -- (ac2-right-up) -- (c-right-up);
    \draw [\thickness] (b-right-up) -- (bc1-right-up) -- (bc2-right-up) -- (c-right-up);

    \draw [\thickness] (ab1-right-up) -- (bc2-right-up);
    \draw [\thickness] (ac1-right-up) -- (bc1-right-up);
    \draw [\thickness] (ab2-right-up) -- (ac2-right-up);

    \draw [\thickness] (a-right-up) -- (a-up);
    \draw [\thickness] (b-right-up) -- (b-up);
    \draw [\thickness] (b-right) -- (b);
    \draw [\thickness] (c-right) -- (c);

\end{tikzpicture}
 \caption{A hypotraceable graph of order 34, obtained by Thomassen, the smallest known to date.}
 \label{fig:Thomassen-hypotraceable}
\end{figure}

In 1974, \citet[Thm.~3.2]{Thomassen74} proved that there are hypotraceable graphs of order $n$ for every $n \in \{34, 37, 39, 40\}$ and every $n \ge 42$.  He showed a construction to obtain a hypotraceable graph that results from the
combination of four hypohamiltonian graphs $G_i$, $i=1,\ldots, 4$, each containing a vertex of degree three, as shown in \cref{fig:Thomassen-hypotraceable}.
The resulting graph has order $\sum_{i = 1}^{4} \card{V(G_i)} - 6$.
If each $G_i$ is isomorphic to the Petersen graph, the resulting graph has order~$34$.
It is the smallest hypotraceable graph known to date. 
The join of this graph with $K_2$ (cf.~\cref{thm:hypotraceable_construction}) gives a graph with $36$ vertices and $121$ edges that has property $\Pleaf{3}$ but not $\Pleaf{2}$.

\medskip
\noindent

\section{Graphs With Property \texorpdfstring{$\Pleaf{k}$}{P(k)} and Without \texorpdfstring{$\Pleaf{k-1}$}{P(k-1)}}
\label{sec:Pk-without-Pk-1}

We now extend the result proved in the previous section for $k=3$, and show a more general result: for every $k\geq 3$ there is a graph with property $\Pleaf{k}$ and without $\Pleaf{k-1}$. 

For that, we first generalize \cref{lem:traceable_join} by considering graphs~$H$ whose minimum leaf number $\lambda(H)$ is bounded by $k$ and studying  how   the join of $H$ with the complete graph $K_k$ is related to property $\Pleaf{k}$. More precisely, we prove the following result.


\begin{lemma}
    \label{lem:join_characterization}
    Let $H$ be a connected graph and let $k \geq 2$.
    Then
    \begin{equation*}
        H \join K_k \text{ has property  }\Pleaf{k}
        \quad\Longleftrightarrow\quad
        \lambda(H) \leq k.
    \end{equation*}
\end{lemma}

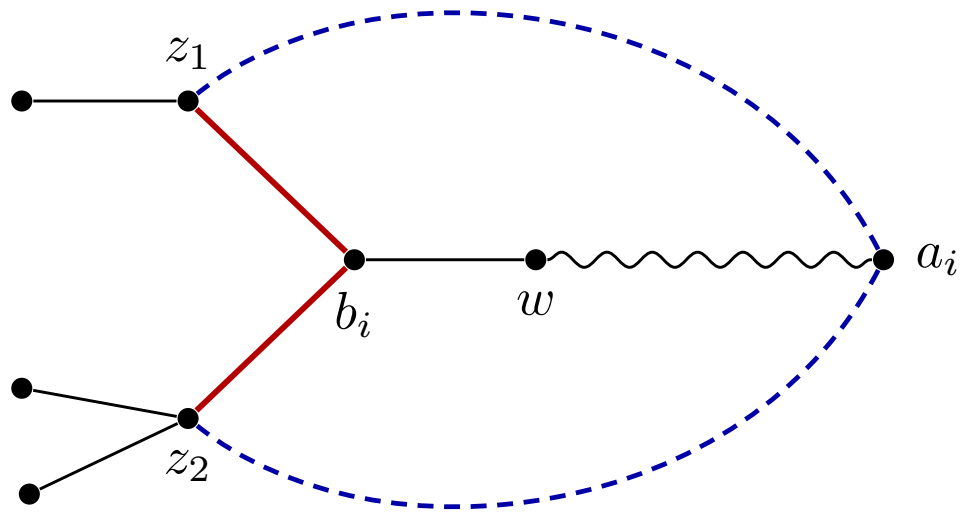
\begin{figure}[H]
    \centering
    \begin{tikzpicture}[font = \small]
        \node[tree vertex, label = below:$b_i$] (b) at (0, 0) {};
        \node[tree vertex, label = below:$w$] (w) at (1.2, 0) {};
        \node[tree vertex, label = right:$a_i$] (a) at (3.5, 0) {};
        \node[tree vertex, label = above:$z_1$] (z1) at (-1.1, 1.05) {};
        \node[tree vertex, label = below:$z_2$] (z2) at (-1.1, -1.05) {};
        \node[tree vertex] (z1a) at (-2.2, 1.05) {};
        \node[tree vertex] (z2a) at (-2.2, -0.85) {};
        \node[tree vertex] (z2b) at (-2.15, -1.55) {};

        \draw[tree edge] (b)--(w);
        \draw[tree edge, decorate,
            decoration = {snake, amplitude = 0.5mm, segment length = 3mm}] (w)--(a);
        \draw[deleted edge] (b)--(z1);
        \draw[deleted edge] (b)--(z2);
        \draw[tree edge] (z1)--(z1a);
        \draw[tree edge] (z2)--(z2a);
        \draw[tree edge] (z2)--(z2b);
        \draw[available edge]
            (a) .. controls (2.6, 1.75) and (0.15, 2.05) .. (z1);
        \draw[available edge]
            (a) .. controls (2.6, -1.75) and (0.15, -2.05) .. (z2);
    \end{tikzpicture}
    \caption{The leaf exchange in the proof of \cref{lem:join_characterization}.
    The wavy line is the $w$--$a_i$ path of $T'$.
    Red edges are deleted, and the dashed blue edges are added, reattaching the subtrees at $z_1$ and $z_2$ to~$a_i$.}
    \label{fig:join-leaf-exchange}
\end{figure}

\begin{proof}
    Let $G \coloneqq H \join K_k$, and let $U$ be the vertex set of $K_k$.
    Suppose first that $G$ has property $\Pleaf{k}$.
    Take a spanning tree $T$ in $G$ with $L(T) = U$, and let $R$ be the graph obtained from $T$ by deleting its leaf set $U$. Note that $R$ is a spanning tree of $H$, and $\card{L(R)} \leq k$. Hence, $\lambda(H) \leq k$.

    For the converse, suppose that $\lambda(H) \leq k$. Let $S\subset V(G)$ with $\card{S}=k$ be the set of the prescribed vertices. 
    We first construct a spanning tree $T$ in $G$ whose leaf set is $U$, and when $S\ne U$, we construct another tree by exchanging each unwanted leaf in $U\setminus S$ with a vertex of $S\setminus U$. We repeat these exchanges until we obtain a spanning tree with leaf set $S$.

    First, take a spanning tree $R$ in  $H$ with at most $k$ leaves and attach each leaf of $R$ to a different vertex of $U$. Then, attach every remaining vertex of $U$ to any vertex of $R$. The resulting spanning tree $T$ has leaf set $U$.

    Now suppose that $S \neq U$.
    Let $A \coloneqq U \setminus S$ and $B \coloneqq S \cap V(H)$, and note that $\card{A} = \card{B}$ since both $U$ and $S$ have $k$ vertices. Set $A = \set{a_1, \ldots, a_t}$ and $B = \set{b_1, \ldots, b_t}$.

    Starting from the spanning tree $T$ with $L(T) = U$ constructed above, we show an iterative procedure to 
    change the current spanning tree to another tree in which $a_i$ becomes an internal vertex and $b_i$ becomes a leaf  of the newly constructed tree (for $i = 1, \ldots, t$). 

    Let $1 \leq i \leq t$, and suppose the exchanges for the pairs $\paren{a_1, b_1}, \ldots, \paren{a_{i - 1}, b_{i - 1}}$ have already been performed, and the current spanning tree is $T'$. Then $a_i$ is a leaf of $T'$ and $b_i$ is an internal vertex of $T'$. When $i=1$, no exchanges have been done and the current spanning tree $T'$ is $T$.
    
    Let $w$ be the neighbor of $b_i$ on the $b_i$--$a_i$ path in $T'$; see \cref{fig:join-leaf-exchange}.
    Replace every edge $b_i z$ of~$T'$ other than $b_i w$ by $a_i z$. (Edge $a_i z$ exists because $a_i$ is universal, and $z$ exists because $b_i$ has degree at least~$2$ in $T'$.) Note that for each $z$, the component of $T'-b_iz$ not containing $w$ is reattached at~$a_i$. Thus, after these changes, the newly obtained graph, say $T''$, is a spanning tree with leaf set 
    $L(T'') = (L(T') \setminus\set{a_i})\cup \set{b_i}$.  Each such vertex $z$ loses the edge $b_i z$ and gains the edge $a_i z$, so its degree is unchanged.
    In particular, every $b_j$ with $j > i$ remains internal.
    
    After repeating the procedure for every pair $(a_i, b_i)$, for $i=1,\ldots, t$,  we obtain a spanning tree of $G$ with leaf set $\paren{U \setminus A} \cup B = S$. Hence, $G$ has property $\Pleaf{k}$.
\end{proof}

Now we use Lemma~\ref{lem:join_characterization} to prove the following result.

\begin{theorem}
    \label{thm:vertex_deletion}
    Let $k \geq 2$, and let $H$ be a $2$-connected graph.
    If
    \begin{equation*}
        \lambda(H) > k
        \quad\text{and}\quad
        \lambda\paren{H - v} \leq k
        \quad\text{for every }v \in V(H),
    \end{equation*}
    then $H \join K_k$ has property $\Pleaf{k + 1}$ but not $\Pleaf{k}$.
\end{theorem}

\begin{proof}
    Let $G \coloneqq H \join K_k$, and let $U$ be the vertex set of $K_k$. Since $\lambda(H) > k$, by \cref{lem:join_characterization} the graph $G$ does not have property $\Pleaf{k}$.

    To show that $G$ has property $\Pleaf{k + 1}$, fix a set $S \subseteq V(G)$ of $k + 1$ vertices.
    Let $v \in S \cap V(H)$.
    The graph $H - v$ is connected, and $\lambda(H - v) \leq k$ by assumption. Since 
    \begin{equation*}
        G - v = \paren{H-v}\join K_k,
    \end{equation*}
    by \cref{lem:join_characterization} we conclude that $G-v$  has 
    property  $\Pleaf{k}$. Hence,  $G - v$ has a spanning tree $T$ with $L(T) = S \setminus \set{v}$.

    It remains to attach $v$ to an internal vertex of $T$, to obtain a spanning tree in $G$ with leaf set $S$.
    Suppose first that some vertex $u \in U$ is an internal vertex  of $T$. In this case, since $u$ is a universal vertex in $G$, we have that $T + uv$ is a spanning tree of $G$ with leaf set $S$. Otherwise, $L(T) = U$.
    Since $H$ is $2$-connected, $v$ has a neighbor~$w$ in $H - v$, which is an internal vertex of~$T$.
    Therefore, $T + vw$ is a spanning tree of $G$ with leaf set~$S$.
\end{proof}

When $k = 2$, the hypotheses of \cref{thm:vertex_deletion} are equivalent to $H$ being hypotraceable. Thus, \cref{thm:vertex_deletion} 
extends to $k\geq 3$ the construction defined in \cref{thm:hypotraceable_construction}.
For a fixed $k\geq 2$, take a vertex $v \in V(H)$.
Since $H$ is $2$-connected, the vertex $v$ has a neighbor in $H - v$.

If $H - v$ were Hamiltonian, we could break a Hamiltonian cycle at a neighbor of $v$ and attach $v$ to obtain a Hamiltonian path of $H$, contradicting $\lambda(H) > k \geq 2$.
Thus $H - v$ is not Hamiltonian, and we may attach~$v$ to a spanning tree of $H - v$ with $\lambda(H - v)$ leaves to conclude that
\begin{equation*}
    k + 1 \leq \lambda(H) \leq \lambda\paren{H - v} + 1 \leq k + 1.
\end{equation*}
Hence, $\lambda(H) = k + 1$ and $\lambda\paren{H - v} = k$ for every $v \in V(H)$.
Thus for $k\geq 2$, the hypotheses of \cref{thm:vertex_deletion} are equivalent to $H$ being $\paren{k + 1}$-leaf-critical.

We now use this extension to show that for a graph with property $\Pleaf{k}$ to have property $\Pleaf{k-1}$, the sufficient condition of having at least $k$ vertices of degree greater than $\card{V(G)}-k$, as stated by \citet[Thm.~2]{GurgelW86}, is tight.
Moreover, the examples have the minimum connectivity implied by $\Pleaf{k}$: they are $(k + 1)$-connected but not $(k + 2)$-connected. This is precisely what the next result shows.

\begin{samepage}
    \begin{theorem}
        \label{thm:tight_counterexamples}
        For every $k \geq 3$, there exists a graph $G$ with property $\Pleaf{k}$ but not $\Pleaf{k - 1}$ and with the following properties:
        \begin{enumerate}
            \item[(i)] $G$ is Hamiltonian;
            \item[(ii)] $\kappa(G) = k + 1$; and
            \item[(iii)] exactly $k - 1$ vertices of $G$ have degree greater than $\card{V(G)} - k$.
        \end{enumerate}
    \end{theorem}
\end{samepage}

\begin{proof}
    The existence of $k$-leaf-critical graphs has been shown in the literature. For $k=3$, \citet{Thomassen74} constructed hypotraceable ($3$-leaf-critical) graphs with $\kappa(H) = 2$.
    For $k\geq 4$, Ozeki, Wiener and Zamfirescu~\cite{OzekiWZ20} constructed $k$-leaf-critical graphs with $\kappa(H) = 2$.
    For $k \geq 3$, let $H$ be a $k$-leaf-critical graph of order~$h$ with $\kappa(H) = 2$, and let
    \begin{equation*}
        G \coloneqq H \join K_{k - 1}.
    \end{equation*}
    Applying \cref{thm:vertex_deletion} with $k$ replaced by $k - 1$, we conclude that $G$ has property $\Pleaf{k}$ but not $\Pleaf{k - 1}$.
    We claim that $G$ satisfies the 3~properties stated in the theorem.

    \medskip
    \noindent
    \emph{Proof of (i).}
    Let $U$ be the vertex set of $K_{k - 1}$.
    Choose a spanning tree $R$ of $H$ with $k$ leaves.
    We partition $R$ into paths by removing one path at a time.
    Whenever the remaining tree is not a path, choose a leaf and let $b$ be its closest branching vertex.
    Deleting the edge incident with $b$ on the path between them separates off a path, possibly a single vertex.
    Since $b$ remains internal, the remaining tree has one fewer leaf.
    After at most $\card{L(R)} - 2$ such steps, the remaining tree has two leaves and is itself a path.
    Together with the detached paths, this gives at most $\card{L(R)} - 1 = k - 1$ vertex-disjoint paths covering $V(H)$.

    Let these paths be $Q_1, \ldots, Q_t$, and choose distinct vertices $u_1, \ldots, u_t$ of $U$.
    Join the end of each $Q_i$ to $u_i$ and $u_i$ to the start of $Q_{i + 1}$, taking indices modulo $t$.
    The added edges exist because the vertices of $U$ are universal.
    Together with the paths $Q_i$, they form a cycle through all vertices of $H$ and the chosen vertices of $U$.
    If a vertex $u \in U$ has not yet been used, replace an edge $xy$ of this cycle by the edges $xu$ and $uy$.
    Both added edges exist because $u$ is universal.
    Repeating this for every unused vertex gives a Hamiltonian cycle of $G$.

    \medskip
    \noindent
    \emph{Proof of (ii).}
    By \cref{lem:basic_properties}, we have $\kappa(G) \geq k + 1$.
    As $\kappa(H) = 2$, there is a two-element set $X \subseteq V(H)$ such that $H - X$ is disconnected.
    The set $U \cup X$ disconnects~$G$, so $\kappa(G) \leq k + 1$.
    Consequently, $\kappa(G) = k + 1$.

    \medskip
    \noindent
    \emph{Proof of (iii).}
    Let $n \coloneqq \card{V(G)}$. Every vertex of $U$ is universal in $G$, and hence has degree $n - 1$.
    It remains to show that no vertex of $V(H)$ has degree greater than $n - k$ in $G$.
    Fix $v \in V(H)$, and let $T$ be a spanning tree of $H - v$ with $k - 1$ leaves.
    The tree $T$ has $h - k$ internal vertices.
    Every neighbor of $v$ in~$H$ must be one of these internal vertices.
    Otherwise, attaching $v$ to a leaf of $T$ would produce a spanning tree of $H$ with only $k - 1$ leaves, contradicting that $\lambda(H) = k$.
    Therefore $d_H(v) \leq h - k$, and
    \begin{equation*}
        d_G(v) = d_H(v) + k - 1 \leq h - 1 = n - k.
    \end{equation*}
    Since $\kappa(H) = 2$, we have $\delta(H) \geq 2$. So $d_H(v) \leq h - k$ gives $h \geq k + 2$ and hence $n = h + k - 1  > 2k$.
    Thus, precisely the $k - 1$ vertices of $U$ have degree greater than $n - k$.
\end{proof}

For every $k \geq 3$, the graph $H$ in \cref{thm:tight_counterexamples} can be chosen to have order $17(k - 1)$~\cite[Prop.~2]{OzekiWZ20}.
Thus, $G = H \join K_{k - 1}$ has order $18(k - 1)$.
In Appendix~\ref{apx:small}, we replace the leaf-critical graphs by a family of graphs obtained from Moon graphs.
This gives graphs with property $\Pleaf{k}$ but not $\Pleaf{k - 1}$ of order $10(k - 1)$.

\section{Weak \texorpdfstring{$k$}{k}-Leaf-Connectedness}
\label{sec:Weak-k-leaf-conn}

Although a $3$-leaf-connected graph might not be Hamilton-connected, it comes quite close.
Every vertex is the endpoint of some Hamiltonian path.
More generally, allowing one leaf to be chosen freely gives $\Pleaf{k} \Rightarrow \Wleaf{k - 1}$ for every $k \geq 3$.

\begin{theorem}
    \label{thm:strong_to_lower_weak}
    Let $k \geq 3$.
    If $G$ has property $\Pleaf{k}$, then $G$ has property $\Wleaf{k - 1}$.
\end{theorem}

\begin{figure}[H]
    \centering
    \begin{tikzpicture}[font = \small]
        \foreach \panel/\shift in {0/0, 1/6.1} {
            \begin{scope}[xshift = \shift cm]
                \draw[draw = black!35, fill = black!3, line width = 0.4pt]
                    (-0.35, 0) ellipse [x radius = 0.5, y radius = 1.15];
                \node at (-0.35, 0) {$S$};
                \node[tree vertex] (r-\panel) at (0.35, 0) {};
                \node[tree vertex, label = above:$b$] (b-\panel) at (1.65, 0) {};
                \node[tree vertex] (s1-\panel) at (-0.35, 0.9) {};
                \node[tree vertex] (s2-\panel) at (-0.35, -0.9) {};
                \node[tree vertex, label = above:$x$] (x-\panel) at (2.35, 0.9) {};
                \node[tree vertex, label = left:$w$] (w-\panel) at (2.35, -0.6) {};
                \node[tree vertex, label = below:$y$] (y-\panel) at (2.35, -1.25) {};
                \draw[tree edge] (s1-\panel)--(r-\panel)--(s2-\panel);
                \draw[tree edge] (r-\panel)--(b-\panel)--(x-\panel);
                \draw[tree edge] (w-\panel)--(y-\panel);
                \ifnum\panel=0
                    \draw[deleted edge] (b-\panel)--(w-\panel);
                    \draw[available edge]
                        (x-\panel) .. controls (3.05, 0.6) and (3.05, -1) .. (y-\panel);
                    \node at (1, -1.95) {$T$};
                \else
                    \draw[added edge]
                        (x-\panel) .. controls (3.05, 0.6) and (3.05, -1) .. (y-\panel);
                    \node at (1, -1.95) {$T'$};
                \fi
            \end{scope}
        }
        \draw[->, tree edge] (3.5, 0)--(4.65, 0);
    \end{tikzpicture}
    \caption{Illustration of the proof of \cref{thm:strong_to_lower_weak}.
    $S$ is marked in gray and the exchange deletes $bw$ and adds $xy$.
    Red edges are deleted, dashed blue edges are available, and solid blue edges have been added.
    The final tree has leaf set $S \cup \set{w}$, preserving every leaf in $S$.}
    \label{fig:lower-weak-exchange}
\end{figure}
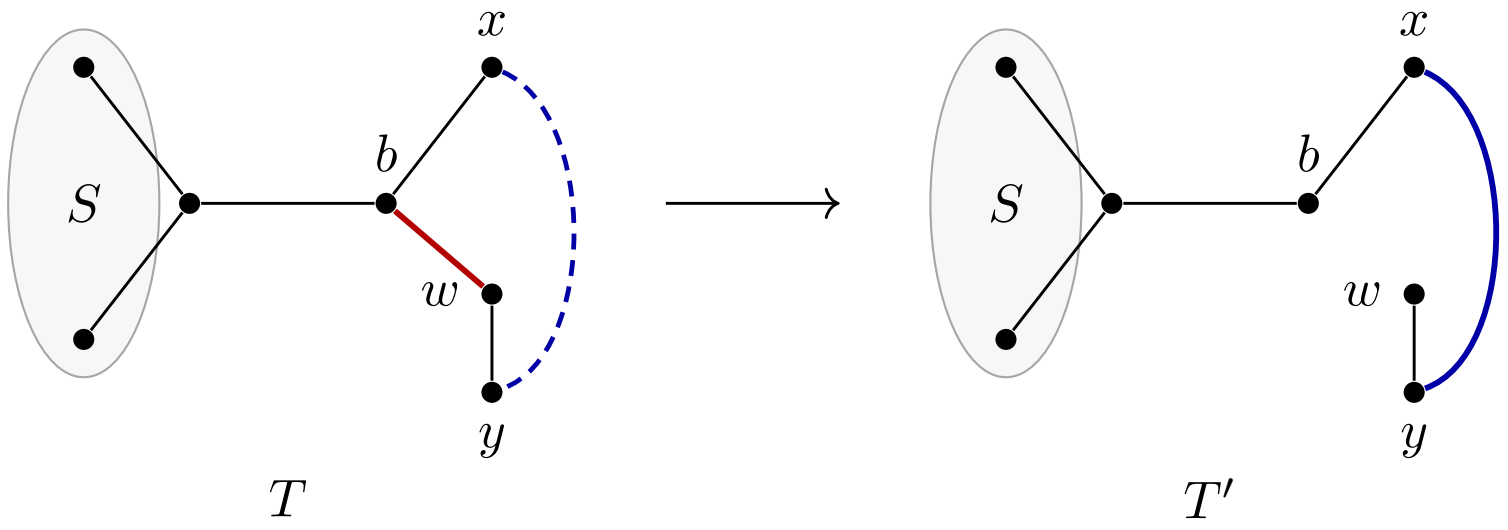

\begin{proof}
    Let $S \subseteq V(G)$ have $k - 2$ vertices.
    We first find a spanning tree with leaf set $S \cup \set{x, y}$, where $x$ and $y$ are adjacent vertices outside $S$.
    We then use $xy$ to reduce the number of leaves by one without changing the leaves in $S$.

    To choose $x$ and $y$, extend $S$ to a $k$-element set $S' \subseteq V(G)$ and take a spanning tree with leaf set $S'$.
    Deleting the leaves in $S$ gives a spanning tree of $G - S$.
    Thus $G - S$ is connected and has at least two vertices.
    Let $xy$ be an edge of $G - S$.

    Since $G$ has $\Pleaf{k}$, let $T$ be a spanning tree with leaf set $S \cup \set{x, y}$.
    Let $b$ be the branching vertex of $T$ closest to $y$, and let $w$ be the neighbor of $b$ on the $b$--$y$ path.
    Such a vertex $b$ exists because $T$ has at least three leaves.
    By the choice of $b$, no vertex on the $w$--$y$ path is a branching vertex of $T$.
    Deleting $bw$ therefore separates the $w$--$y$ path from the rest of the tree, which contains $x$.
    The edge $xy$ reconnects these two components, so
    \begin{equation*}
        T' \coloneqq T - bw + xy
    \end{equation*}
    is a spanning tree; see \cref{fig:lower-weak-exchange}.
    Since $d_T(b) \geq 3$, the vertex $b$ remains internal, while $x$ becomes internal after the edge $xy$ is added.
    If $w = y$, then $y$ remains a leaf; otherwise $y$ becomes internal and $w$ becomes a leaf.
    Thus $T'$ has exactly $k - 1$ leaves and contains every vertex of $S$ among them.
    This proves $\Wleaf{k - 1}$.
\end{proof}

The preceding exchange reduces the number of leaves while preserving those prescribed.
We next use the degree bound implied by $\Pleaf{k}$ to create an additional leaf.

\begin{proposition}
    \label{prop:strong_to_higher_weak}
    Let $k \geq 2$, and let $G$ have order $n \geq k + 2$.
    If $G$ has property $\Pleaf{k}$, then $G$  has property $\Wleaf{k + 1}$.
\end{proposition}

\begin{proof}
    By \cref{lem:basic_properties}, we have $\delta(G) \geq k + 1$.
    Fix a $k$-element set $S$, and let $T$ be a spanning tree with $L(T) = S$.
    Root $T$ at an internal vertex $r$, which exists because $n \geq k + 2$.
    Every component of $T - r$ contains at least one leaf, so $d_T(r) \leq k$.
    As $d_G(r) \geq k + 1$, choose $v \in N_G(r) \setminus N_T(r)$, and let $v^{-}$ be the parent of $v$.
    We detach $v$ from its parent and attach it directly to $r$, obtaining $T' \coloneqq T - vv^{-} + vr$.
    The edge $vv^{-}$ lies on the unique cycle of $T + vr$, so $T'$ is a spanning tree.

    Passing from $T$ to $T'$ leaves the degree of $v$ unchanged, increases the degree of $r$ by one, and decreases the degree of $v^{-}$ by one.
    If $d_T\paren{v^{-}} = 2$, then $v^{-}$ becomes a new leaf and $L(T') = S \cup \set{v^{-}}$.
    If $d_T\paren{v^{-}} \geq 3$, no leaf changes; replace $T$ by $T'$ and repeat with the same root $r$.
    While the leaf set remains $S$, we have $d_T(r) \leq k < d_G(r)$, so another exchange is always possible.
    Each exchange increases $d_T(r)$, so eventually one must create a new leaf.
    The resulting spanning tree has exactly $k + 1$ leaves, including every vertex of $S$, which proves $\Wleaf{k + 1}$.
\end{proof}

Weak $k$-leaf-connectedness is not downward monotone either, as we show in the following result.

\begin{proposition}
    \label{prop:weak_not_downward}
    For every $k \geq 3$, there is a graph with property $\Wleaf{k}$ but not $\Wleaf{k - 1}$.
\end{proposition}

\begin{proof}
    The proof follows the same steps as those of \cref{thm:vertex_deletion}, so we highlight only the main differences.
    Let $H$ be a $k$-leaf-critical graph as in the proof of \cref{thm:tight_counterexamples}, and set $G \coloneqq K_{k - 2} \join H$ and $U \coloneqq V(K_{k - 2})$.
    To show that $G$ has $\Wleaf{k}$, fix a $\paren{k - 1}$-element set $S \subseteq V(G)$ and choose $v \in S \cap V(H)$.
    Let $R$ be a spanning tree of $H - v$ with $k - 1$ leaves.
    Since $S \setminus \set{v}$ has only $k - 2$ vertices, some leaf $\ell$ of $R$ lies outside $S$.
    Attach the vertices of $U$ to the other leaves of $R$, obtaining a spanning tree of $G - v$ with leaf set $U \cup \set{\ell}$.
    As in the proof of \cref{lem:join_characterization}, exchange the leaves in $U \setminus S$ for those in $\paren{S \setminus \set{v}} \cap V(H)$ to obtain a spanning tree $T$ of $G - v$ with leaf set $\paren{S \setminus \set{v}} \cup \set{\ell}$.
    If some vertex of $U$ is internal in $T$, attach $v$ to that vertex.
    Otherwise, $\ell$ is the only leaf of $T$ in $H - v$, and the $2$-connectedness of $H$ gives an internal neighbor of $v$ to which we can attach it.
    In either case, the resulting spanning tree has exactly $k$ leaves, including every vertex of $S$.

    If $G$ had property $\Wleaf{k - 1}$, there would be a spanning tree with exactly $k - 1$ leaves, including every vertex of $U$.
    Deleting $U$ would leave a spanning tree of $H$ with at most $k - 1$ leaves, contradicting $\lambda(H) = k$.
\end{proof}

\section{Hamiltonian Cycles and Paths in Graphs With Property \texorpdfstring{$\Pleaf{k}$}{P(k)}} \label{sec:hamiltonicity-traceability}

By \cref{thm:hypotraceable_construction,thm:strong_to_lower_weak}, a $3$-leaf-connected graph need not be Hamilton-connected, but it is always homogeneously traceable. 
Let $k \geq 3$.
Of course, when $k \geq n/2$, an $n$-vertex graph $G$ with property $\Pleaf{k}$ is Hamiltonian because $\delta(G)\geq n/2+1$.
Let us now consider the case $k < n/2$. All graphs with property $\Pleaf{k}$ but not $\Pleaf{k-1}$ of Section~\ref{sec:Pk-without-Pk-1} have at least~$k-1$ universal vertices.
The following result shows that at least $k-2$ universal vertices guarantee that a graph with property $\Pleaf{k}$ is Hamiltonian when $n > k \geq 3$.

\begin{proposition}
    \label{prop:universal_hamiltonian}
    Let  
    $G$ be a graph with property $\Pleaf{k}$, $k\ge 3$.  If $G$ has at least $k - 2$ universal vertices, then $G$ is Hamiltonian.
\end{proposition}

\begin{proof}
    Choose a set $U$ of $k - 2$ universal vertices.
    We cover $G - U$ by at most $k - 2$ vertex-disjoint paths and then use the vertices of $U$ to join them into a Hamiltonian cycle.
    By \cref{thm:strong_to_lower_weak}, there is a spanning tree $T$ with exactly $k - 1$ leaves in which every vertex of $U$ is a leaf.
    Deleting the vertices of $U$ gives a spanning tree $R$ of $G - U$.
    Deleting a leaf removes that leaf and can create a new leaf only at its neighbor.
    The number of leaves therefore cannot increase, so $\card{L(R)} \leq k - 1$.

    We partition $R$ into paths by removing one path at a time.
    Whenever the remaining tree is not a path, choose a leaf and let $b$ be its closest branching vertex.
    Deleting the edge incident with $b$ on the path between them separates off a path, possibly a single vertex.
    Since $b$ remains internal, the remaining tree has one fewer leaf.
    After at most $\card{L(R)} - 2$ such steps, the remaining tree has two leaves and is itself a path.
    Together with the detached paths, this gives at most $\card{L(R)} - 1 \leq k - 2$ vertex-disjoint paths covering $V(G) \setminus U$.

    As in the proof of \cref{thm:tight_counterexamples}(i), we join these paths cyclically using the vertices of $U$ and insert any unused vertices along edges of the resulting cycle.
    The resulting cycle is Hamiltonian.
\end{proof}

In particular, the result above implies that all $k$-leaf-connected graphs that we constructed in Section~\ref{sec:Pk-without-Pk-1} are Hamiltonian.

We next show that every graph with property $\Pleaf{k}$ is traceable for $2 \leq k \leq 4$.
The cases $k = 2$ and $k = 3$ follow from Hamilton-connectedness and \cref{thm:strong_to_lower_weak}, respectively.
More generally, we obtain the following bound on the minimum leaf number, which implies the result for $k = 4$.

\begin{theorem}
    \label{thm:min_leaf_bound}
  If $G$ is a graph with property $\Pleaf{k}$, $k \geq 3$, then 
 $\lambda(G) \leq \lceil {k}/{2} \rceil$.
\end{theorem}

\begin{figure}[H]
    \centering
    \begin{tikzpicture}[font = \small]
        \foreach \panel/\shift/\leafword in {0/0/four, 1/5/three, 2/10/two} {
            \begin{scope}[xshift = \shift cm]
                \node[tree vertex, label = above:$b_1$] (b1-\panel) at (0.35, 0) {};
                \node[tree vertex, label = above:$b_2$] (b2-\panel) at (1.65, 0) {};
                \node[tree vertex, label = above:$x_1$] (x1-\panel) at (-0.35, 0.9) {};
                \node[tree vertex, label = above:$x_2$] (x2-\panel) at (2.35, 0.9) {};
                \node[tree vertex, label = right:$w_1$] (w1-\panel) at (-0.35, -0.6) {};
                \node[tree vertex, label = left:$w_2$] (w2-\panel) at (2.35, -0.6) {};
                \node[tree vertex, label = below:$y_1$] (y1-\panel) at (-0.35, -1.25) {};
                \node[tree vertex, label = below:$y_2$] (y2-\panel) at (2.35, -1.25) {};
                \draw[tree edge] (x1-\panel)--(b1-\panel)--(b2-\panel)--(x2-\panel);
                \draw[tree edge] (w1-\panel)--(y1-\panel);
                \draw[tree edge] (w2-\panel)--(y2-\panel);
                \ifnum\panel=0
                    \draw[deleted edge] (b1-\panel)--(w1-\panel);
                    \draw[tree edge] (b2-\panel)--(w2-\panel);
                    \draw[available edge] (x1-\panel) .. controls (-1.05, 0.6) and (-1.05, -1) .. (y1-\panel);
                \else
                    \draw[added edge] (x1-\panel) .. controls (-1.05, 0.6) and (-1.05, -1) .. (y1-\panel);
                \fi
                \ifnum\panel<2
                    \draw[available edge] (x2-\panel) .. controls (3.05, 0.6) and (3.05, -1) .. (y2-\panel);
                \else
                    \draw[added edge] (x2-\panel) .. controls (3.05, 0.6) and (3.05, -1) .. (y2-\panel);
                \fi
                \ifnum\panel=1
                    \draw[deleted edge] (b2-\panel)--(w2-\panel);
                \fi
                \node at (1, -1.95) {$T_{\panel}$: \leafword\ leaves};
            \end{scope}
        }
        \draw[->, tree edge] (3.2, 0)--(3.8, 0);
        \draw[->, tree edge] (8.2, 0)--(8.8, 0);
    \end{tikzpicture}
    \caption{Illustration of the case $k = 4$ of the successive leaf exchanges in the proof of \cref{thm:min_leaf_bound}.
    Red edges are deleted, dashed blue edges are available, and solid blue edges have been added.}
    \label{fig:min-leaf-bound}
\end{figure}
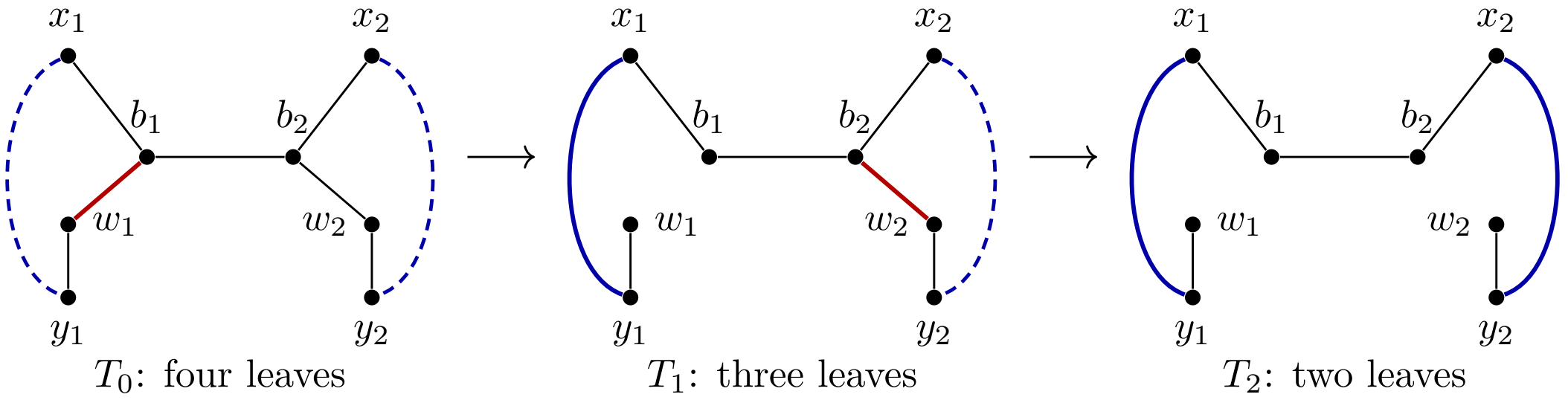

\begin{proof}
    Set $q \coloneqq \lfloor k/2 \rfloor$, and let $n = \card{V(G)}$.
    If $k= n- 1$, then $G$ is complete. Thus $G$ has a Hamiltonian path, and the result follows. So, let us assume that $n \geq k + 2$. We begin by finding in $G$ a matching of size $q$.
    By \cref{lem:basic_properties}, we have $\delta(G) \geq k + 1$.
    Let $M$ be a maximal matching of~$G$.
    Suppose that $\card{M} < q$.
    Since $2\card{M} < 2q \leq k < n$, some vertex $z$ is not covered by $M$.
    By the maximality of $M$, every neighbor of $z$ is an endpoint of an edge in $M$.
    Hence,
    \begin{equation*}
        k + 1 \leq \delta(G) \leq d_G(z) \leq 2\card{M} < 2q \leq k,
    \end{equation*}
    a contradiction.
    Thus, $\card{M} \ge q$. 
    Let $x_1y_1, \ldots, x_qy_q$ be a set of 
    $q$ edges in $M$. 

    Extend the set of their $2q$ endpoints to a $k$-element set $S$, and let $T_0$ be a spanning tree with $L(T_0) = S$.
    We use the edges $x_iy_i$ successively to reduce the number of leaves of the current spanning tree.
    Suppose that the spanning tree $T_{i - 1}$ has been constructed and that $x_i$ and $y_i$ are leaves of $T_{i - 1}$.
    Before the $i$th exchange, the tree has at least $k - q + 1 \geq 3$ leaves, so it has a branching vertex.
    Let $b_i$ be the branching vertex closest to $y_i$, and let $w_i$ be the neighbor of $b_i$ on the $b_i$--$y_i$ path in $T_{i-1}$.
    By the choice of $b_i$, no vertex on the $w_i$--$y_i$ path is a branching vertex.
    Deleting the edge $b_iw_i$ separates the $w_i$--$y_i$ path from the rest of the tree, which contains $x_i$.
    
    Consequently,
    \begin{equation*}
        T_i \coloneqq T_{i - 1} - b_iw_i + x_iy_i
    \end{equation*}
    is a spanning tree; see \cref{fig:min-leaf-bound}.
     
    In $T_i$ the vertex $b_i$ remains internal and $x_i$ becomes internal.
    If $w_i = y_i$, then $y_i$ remains a leaf of $T_i$.
    Otherwise, $y_i$ becomes internal and $w_i$ becomes a leaf.
    In either case, $T_i$ has one fewer leaf than $T_{i - 1}$, and every leaf other than $x_i$ and $y_i$ remains a leaf.
    Since the edges $x_1y_1, \ldots, x_qy_q$ are pairwise vertex-disjoint, the endpoints of every edge not yet used remain leaves.
    We may therefore perform all $q$ exchanges and obtain the final tree $T_q$ with
    \begin{equation*}
        k - q = k - \left\lfloor \frac{k}{2} \right\rfloor = \left\lceil \frac{k}{2} \right\rceil
    \end{equation*}
    leaves, as we wanted to prove.
\end{proof}

For $k=4$, the previous theorem implies the following result.

\begin{corollary}
    \label{cor:four_leaf_traceable}
    Every $4$-leaf-connected graph is traceable.
\end{corollary}

For claw-free graphs, we obtain the same conclusion for every $k \geq 5$.
Recall that a graph is \emph{claw-free} if it has no induced subgraph isomorphic to $K_{1,3}$.
Claw-free graphs form an important class in Hamiltonian graph theory: they include all line graphs and are the subject of several classical hamiltonicity conjectures and results~\cite{Shepherd91,KaiserV12}.
In fact, the following stronger result holds.

\begin{proposition}    \label{prop:claw_free_traceable}
    Let $2 \leq k < n$, and let $G$ be a claw-free graph of order $n$ with property $\Pleaf{k}$. Then $G$ is traceable.
    Moreover, if $k \geq 5$, then $G$ is Hamilton-connected.
\end{proposition}

\begin{proof}
    The case $k = 2$ is immediate. If $k = 3$, by \cref{thm:strong_to_lower_weak} we have that $G$ is homogeneously traceable, and if $k = 4$, by \cref{cor:four_leaf_traceable} we have that $G$ is traceable.

    Suppose that $k \geq 5$.
    If $n = k + 1$, then $G$ is complete and hence Hamilton-connected.
    If $n \geq k + 2$, then \cref{lem:basic_properties} implies that $G$ is $(k + 1)$-connected, hence $5$-connected, and $\delta(G) \geq k + 1 \geq 6$.
    \citet[Thm.~26]{KaiserV12} proved that every $5$-connected claw-free graph with minimum degree at least six is Hamilton-connected, which completes the proof.
\end{proof}

Our constructions do not settle whether $\Pleaf{k}$ implies $\Pleaf{k - 1}$ for claw-free graphs, because none of them is claw-free.
To see this, let $G \coloneqq H \join K_{k - 1}$ be one of these counterexamples, where $H$ is connected and nontraceable.
Let $Q$ be a longest path of $H$, and let $a$ and $b$ be its endpoints.
Since~$H$ is nontraceable, $Q$ is not spanning.
Since~$H$ is connected, some vertex $x$ outside $Q$ has a neighbor $y$ on $Q$.
By the maximality of $Q$, the vertex $x$ is adjacent to neither $a$ nor $b$.
The vertices~$a$ and $b$ are also nonadjacent.
Otherwise, the edge $ab$ closes $Q$ into a cycle; deleting one of the two cycle edges incident with $y$ and adding $xy$ produces a path with vertex set $V(Q) \cup \set{x}$, contradicting the maximality of $Q$.
Thus $\set{a, b, x}$ is an independent set in $H$.
Any vertex of $K_{k - 1}$, together with $a$, $b$, and $x$, therefore induces a claw in $G$.

\section{Concluding Remarks}
\label{sec:conclusion}



We started this work with the aim of establishing whether the $k$-leaf-connectedness property is downward monotone.
The core of this work is how we settled this in the negative. Later, the search for a smaller example led us to a $20$-vertex graph that we could generalize in an unexpected way: we were able to characterize graphs  of the form $H\join K_k$ that have property $\Pleaf{k+1}$ but not $\Pleaf{k}$.
We introduced and studied the closely related concept of weak $k$-leaf-connectedness and its relation with $k$-leaf-connectedness.
In particular, we proved that every $k$-leaf-connected graph is weakly $(k - 1)$-leaf-connected for $k \geq 3$.
This concept is interesting in its own right and seems to deserve a more complete study.

In studying the monotonicity of $k$-leaf-connectedness, we also examined its relations with Hamiltonicity and traceability.
We showed that every $k$-leaf-connected graph has a spanning tree with at most $\lceil k/2 \rceil$ leaves for $k \geq 3$, which implies that every $4$-leaf-connected graph is traceable.
We believe that further studies on the relations between these concepts may lead to interesting results.

\section*{AI Methodology}

A generative AI model assisted in discovering the class of graphs mentioned in \cref{thm:hypotraceable_construction}.
The authors conducted a computational search to find graphs with the desired properties, as mentioned in Section~\ref{sec:intro}, by slightly weakening a known sufficient condition for a $3$-leaf-connected graph to be $2$-leaf-connected.
This idea, combined with the unsuccessful attempts, narrowed the tests culminating in the construction based on hypotraceable graphs. After finding the results for $k = 3$, the authors generalized them independently to any larger~$k$, using AI only to consult the literature. 
The same AI model was used to write the search routine that found the smaller $20$-vertex example for $k=3$ presented in Appendix~\ref{apx:small}. 
The family that generalizes this small example to all $k > 3$ and the corresponding proof were given by the authors.
In addition, the AI model was used to verify the proofs, improve the writing, and generate the TikZ code of the figures.
The authors take full responsibility for the contents presented in this work.

\bibliographystyle{plainnat}
\bibliography{bibliography}

\medskip

\appendix

\section{Smaller graphs with property \texorpdfstring{$\Pleaf{k}$}{P(k)} but not \texorpdfstring{$\Pleaf{k - 1}$}{P(k - 1)}}
\label{apx:small}

We now describe a smaller graph $\widehat{G}_3$ with property $\Pleaf{3}$ and without property $\Pleaf{2}$ found using a computational search.
Again, we have that $\widehat{G}_3\coloneqq  H\join K_2$, but in this case $H$ is not hypotraceable. Later we show how to generalize this construction.

\medskip
\noindent{\textbf{Construction of the graph $\bm{H}$.}}
We construct $H$ from the complete graph $K_4$ in the following way. 
First, we replace each original vertex $v$ from $K_4$ with a triangle $T_v$. 
Then, for each vertex $v$ of $K_4$, we take the three original edges of $K_4$ that were incident to $v$ and make each of them incident to a distinct vertex of $T_v$.
After this, we subdivide each edge that connects two distinct triangles.

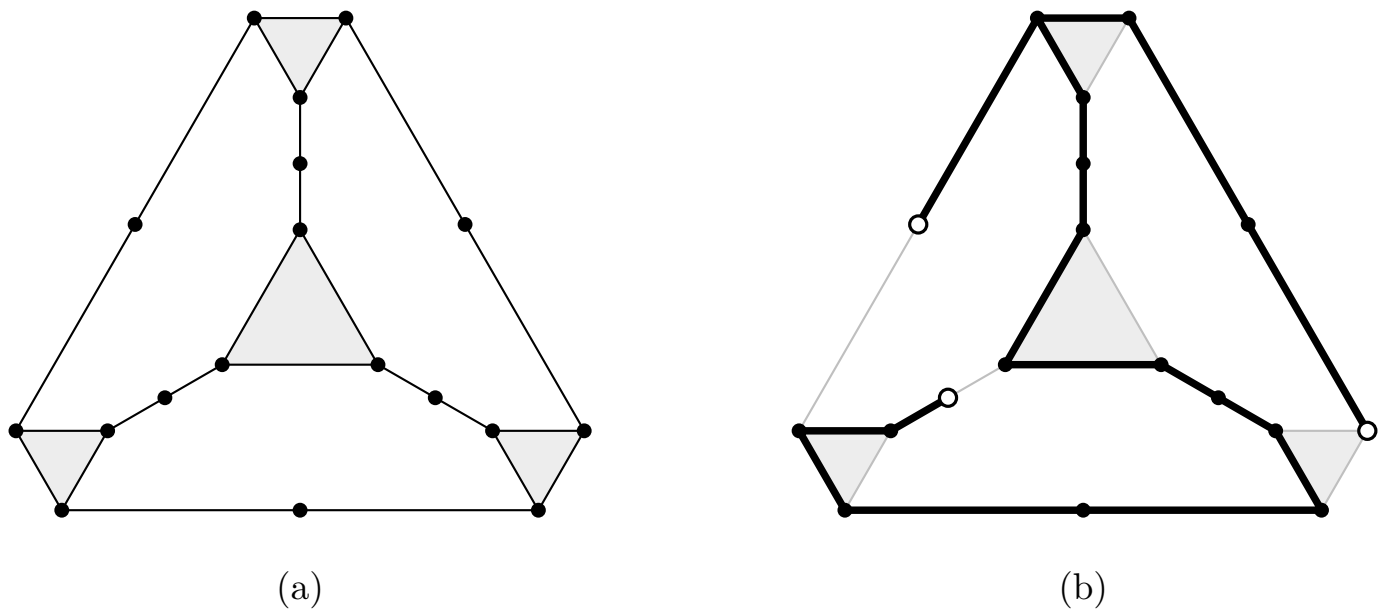
\begin{figure}[H]
    \centering
    \begin{tikzpicture}[scale = 0.7,  
        transform shape,  
        font = \small,
        cell/.style = {fill = black!7},
        other edge/.style = {draw = black!25},
        tree/.style = {line width = 1.4pt},
        leaf/.style = {circle, draw, fill = white, minimum size = 4.6pt, inner sep = 0pt, line width = 0.6pt}
    ]

        \def\R{2.6}
        \def\r{0.5}
        \def\c{0.85}

        \foreach \panel/\shift in {0/0, 1/7.4} {
            \begin{scope}[xshift = \shift cm]

                \coordinate (P1-\panel) at (90:\R);
                \coordinate (P2-\panel) at (210:\R);
                \coordinate (P3-\panel) at (330:\R);
                \coordinate (P4-\panel) at (0, 0);

                \coordinate (a12-\panel) at ($(P1-\panel) + (150:\r)$);
                \coordinate (a13-\panel) at ($(P1-\panel) + (30:\r)$);
                \coordinate (a14-\panel) at ($(P1-\panel) + (270:\r)$);
                \coordinate (a21-\panel) at ($(P2-\panel) + (150:\r)$);
                \coordinate (a23-\panel) at ($(P2-\panel) + (270:\r)$);
                \coordinate (a24-\panel) at ($(P2-\panel) + (30:\r)$);
                \coordinate (a31-\panel) at ($(P3-\panel) + (30:\r)$);
                \coordinate (a32-\panel) at ($(P3-\panel) + (270:\r)$);
                \coordinate (a34-\panel) at ($(P3-\panel) + (150:\r)$);
                \coordinate (a41-\panel) at ($(P4-\panel) + (90:\c)$);
                \coordinate (a42-\panel) at ($(P4-\panel) + (210:\c)$);
                \coordinate (a43-\panel) at ($(P4-\panel) + (330:\c)$);

                \foreach \i/\j in {1/2, 1/3, 1/4, 2/3, 2/4, 3/4} {
                    \coordinate (b\i\j-\panel) at ($(a\i\j-\panel)!0.5!(a\j\i-\panel)$);
                }

                \foreach \i/\j/\k in {1/2/3, 2/1/3, 3/1/2} {
                    \fill [cell] (a\i\j-\panel) -- (a\i\k-\panel) -- (a\i4-\panel) -- cycle;
                }
                \fill [cell] (a41-\panel) -- (a42-\panel) -- (a43-\panel) -- cycle;

                \ifnum\panel=0
                    \def\edgestyle{}
                \else
                    \def\edgestyle{other edge}
                \fi
                \foreach \i/\j/\k in {1/2/3, 2/1/3, 3/1/2} {
                    \draw [\edgestyle] (a\i\j-\panel) -- (a\i\k-\panel) -- (a\i4-\panel) -- cycle;
                }
                \draw [\edgestyle] (a41-\panel) -- (a42-\panel) -- (a43-\panel) -- cycle;
                \foreach \i/\j in {1/2, 1/3, 1/4, 2/3, 2/4, 3/4} {
                    \draw [\edgestyle] (a\i\j-\panel) -- (b\i\j-\panel) -- (a\j\i-\panel);
                }

                \ifnum\panel=1
                    \draw [tree] (a31-\panel) -- (b13-\panel) -- (a13-\panel) -- (a12-\panel)
                        -- (a14-\panel) -- (b14-\panel) -- (a41-\panel) -- (a42-\panel)
                        -- (a43-\panel) -- (b34-\panel) -- (a34-\panel) -- (a32-\panel)
                        -- (b23-\panel) -- (a23-\panel) -- (a21-\panel) -- (a24-\panel)
                        -- (b24-\panel);
                    \draw [tree] (a12-\panel) -- (b12-\panel);
                \fi

                \foreach \v in {
                    a12, a13, a14, a21, a23, a24, a31, a32, a34, a41, a42, a43,
                    b12, b13, b14, b23, b24, b34} {
                    \node [dot] at (\v-\panel) {};
                }

                \ifnum\panel=0
                    \node at (0, -2.55) {(a)};
                \else
                    \foreach \v in {a31, b12, b24} {
                        \node [leaf] at (\v-\panel) {};
                    }
                    \node at (0, -2.55) {(b)};
                \fi

            \end{scope}
        }

    \end{tikzpicture}
    \caption{\textbf{(a)} The graph $H= H(K_4)$: the six vertices of degree two form the set $A$, and the 12 triangle vertices form the set $B$.  \textbf{(b)} A spanning tree (bold) in $H$  with three leaves (hollow), one in~$B$ and two in~$A$.
    The graph $\widehat{G}_3 \coloneqq H \join K_2$ has property $\Pleaf{3}$ but not property $\Pleaf{2}$.}
    \label{fig:H18}
\end{figure}

This construction can be applied to any cubic graph, say $F$,
and in this case we write that $H = H(F)$ to mean that $H$ is obtained  from $F$ through this construction.  See the graph $H=H(K_4)$ in \cref{fig:H18}(a). 
Call $A$ the set of the $6$ subdivision vertices, and $B$ the set of the $12$ triangle vertices. Thus, $H$ has 18 vertices.

In the example above, we have $H=H(K_4)$, and we claim that the graph $\widehat{G}_3 \coloneqq  H (K_4) \join K_2$ has property $\Pleaf{3}$ but not property $\Pleaf{2}$. Instead of proving this particular result,
we will prove a more general result that includes this case.

\medskip

\begin{figure}[H]
    \centering
    \begin{tikzpicture}[font=\small, chord/.style={blue!65!black, line width=0.8pt}]
        \foreach \k/\offset in {3/0,4/6} {
            \begin{scope}[xshift=\offset cm]
                \pgfmathtruncatemacro{\order}{2*\k}
                \pgfmathtruncatemacro{\opposite}{\k+1}
                \foreach \i in {1,...,\order} {
                    \pgfmathsetmacro{\angleV}{90-360*(\i-1)/\order}
                    \coordinate (v\i) at (\angleV:1.55);
                    \node at (\angleV:1.94) {$v_{\i}$};
                }
                \draw[line width=0.8pt] (v1) \foreach \i in {2,...,\order} { -- (v\i) } -- cycle;
                \foreach \i in {2,...,\k} {
                    \pgfmathtruncatemacro{\j}{\order+2-\i}
                    \draw[chord] (v\i) -- (v\j);
                }
                \draw[chord, preaction={draw=white, line width=3pt}] (v1) -- (v\opposite);
                \foreach \i in {1,...,\order} {
                    \fill (v\i) circle (1.8pt);
                }
            \end{scope}
        }
    \end{tikzpicture}
    \caption{The Moon graphs $M_{2k}$ for $k=3$ (left) and $k=4$ (right). The chords are shown in blue.}
    \label{fig:moon-graphs}
\end{figure}
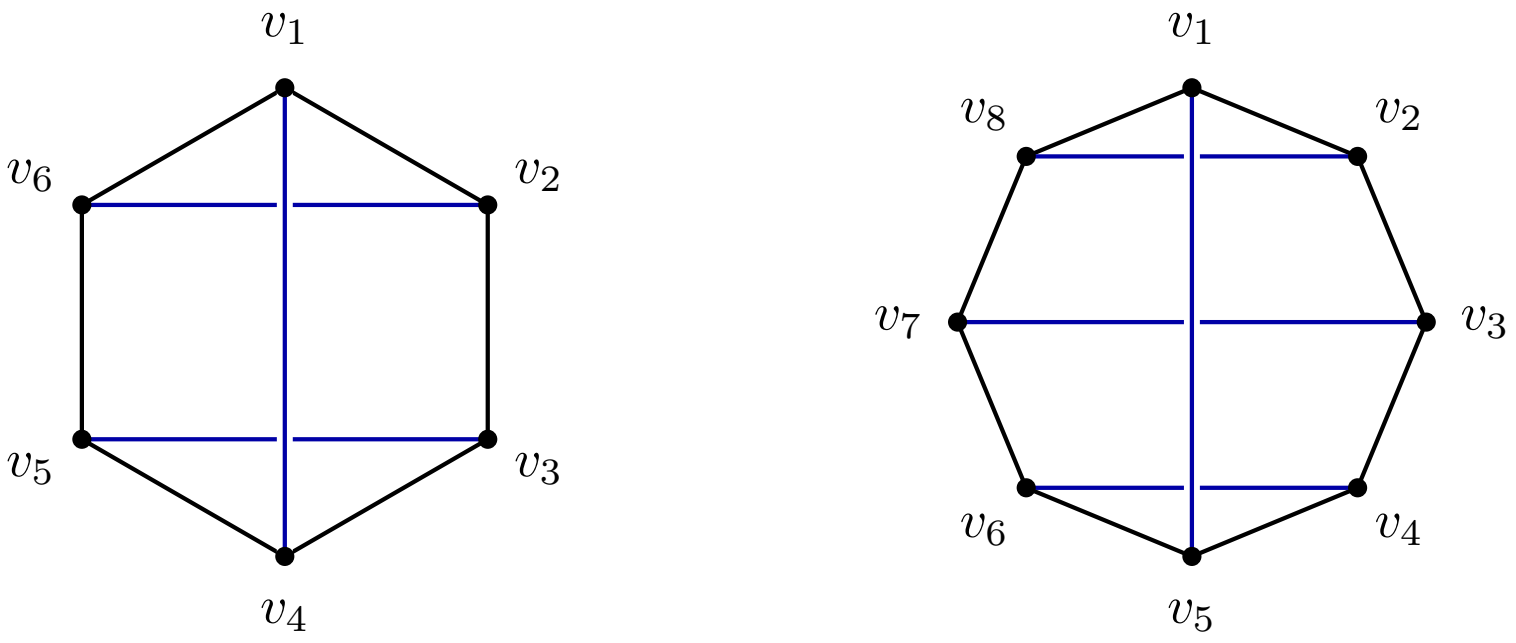

\noindent \textbf{Definition.}  Let $k\ge 2$ and let $M_{2k}$ be the simple graph that consists of a Hamiltonian cycle of length~$2k$ together with $k$ chords, as shown in \cref{fig:moon-graphs}. The graph $M_4$ is the complete graph~$K_4$. For $k\geq 3$, $M_{2k}$ has a Hamilton cycle $C=(v_1,v_2,\ldots, v_{2k})$ and the $k$ chords $v_2 v_{2k}$, $v_3v_{2k-1}$, \ldots, $v_kv_{k+2}$ and $v_1v_{k+1}$. For $k\ge 2$ the graph $M_{2k}$ is the cubic graph that we have mentioned in the introductory section of this work, introduced by Moon~\cite{Moon65} and proved to be Hamilton-connected.
Moon has also defined $M_n$ for $n$ odd, $n\ge 5$, but his graph has a vertex of degree~$4$, so we consider only the case of graphs of even order.

The result on the graph $\widehat{G}_3\coloneqq  H(M_{4})\join K_2$  can be generalized as follows.

\begin{proposition}
  \label{prop:GeneralizedMoon}
  Let $k\ge 2$ and let $M_{2k}$ be the Hamilton-connected graph that consists of a Hamiltonian cycle of length $2k$ together with $k$ chords, as shown in \cref{fig:moon-graphs}. Then the following holds:
  \begin{itemize}
  \item[(i)] Let $H=H(M_{2k})$. The graph $H$ is subcubic and has $9k$ vertices. Moreover,  $\lambda(H) =k+1$ and every vertex in $H$ is a leaf of some spanning tree of $H$ with $k+1$ leaves.
    
\item[(ii)] The graph  $\widehat{G}_{k+1}\coloneqq  H(M_{2k})\join K_k$  has property $\Pleaf{k+1}$ but not $\Pleaf{k}$, and has order $10k$.
\end{itemize}
\end{proposition}

\begin{proof}
  Let $H=H(M_{2k})$. \textit{Proof of (i).}  Let $A$ be the set of the subdivision vertices of $H$ and $B$ the set of vertices in the triangles of $H$.  Then $\card{B} = 3(2k)$ and $\card{A}= 2k + k$, and $\card{V(H)}= 9k$.

  Let us prove first that $\lambda(H) =k+1$.  Let $T$ be a spanning tree of $H$, and let $\ell_A \coloneqq \card{L(T) \cap A}$ and $\ell_B \coloneqq \card{L(T) \cap B}$.  Note that there are $6k$ edges incident with a vertex in $A$. In $T$, the vertices in $A$ have degree one or two, so~$T$ has $6k - \ell_A$ edges with one endpoint in $A$ and the other in $B$.  Since~$T$ has $9k - 1$ edges, it has $(9k-1) - (6k - \ell_A)= 3k + \ell_A -1$ edges inside the triangles.  In each triangle, the number of edges of $T$ inside it plus the number of leaves of $T$ in it is at least two.  Indeed, if it contains no edge of $T$, all three vertices are leaves; if it contains one edge of $T$, the remaining vertex is a leaf.  Summing up over the $2k$ triangles gives
    $$3k + \ell_A - 1 + \ell_B \geq 4k,$$
  
\noindent and hence,  $\card{L(T)} = \ell_A + \ell_B \geq k+1$.
  
Now we show that $\lambda(H) = k+1$.  Let $C$ be a Hamiltonian cycle of $M_{2k}$, and let $C(H)$ be a cycle in $H$ corresponding to $C$ that traverses all vertices of each triangle in $H$. Let $T$ be the subgraph of~$H$ obtained by deleting one edge $e$ of $C(H)$ that is not inside a triangle, and also deleting one edge of each of the $k$ subdivided chords of $C$.  Note that $T$ is a spanning tree of $H$ (that can be seen as a caterpillar consisting of the spine $C(H)-e$ and $k$ legs). As $T$ has $k+1$ leaves, it follows that $\lambda(H) = k+1$. All leaves of $T$ are vertices of $A$.

To show that every vertex in $H$ is a leaf of some spanning tree of $H$ with $k+1$ leaves, it remains to show that there is such a spanning tree with a leaf, say $b$, when $b\in B$ (it suffices to consider only one of the triangles).  From the previous tree $T$, making some changes, we can obtain a  spanning tree containing $b$ as a leaf (we leave the details to the reader).  This completes the proof of (i).

\textit{Proof of (ii).}
By the previous result,  $\lambda(H) = k+1$ and every vertex in  $H$ is a leaf of some spanning tree with~$k+1$ leaves.

Let $\widehat{G}_{k+1} \coloneqq  H \join K_{k}$. Since $\lambda(H) = k+1$, by \cref{lem:join_characterization}, $\widehat{G}_{k+1}$ does not have property $\Pleaf{k}$.  Now we show that $\widehat{G}_{k+1}$ has property $\Pleaf{k+1}$.
Let $U$ be the set of vertices of $K_k$. Let $S \subseteq V(\widehat{G}_{k+1})$ be a set of $k+1$ vertices, and choose $w \in S \cap V(H)$.  Let $R$ be a spanning tree of $H$ with~$k+1$ leaves, one of which is $w$.  Attach the $k$ vertices of $U$ to distinct leaves of $R$ other than~$w$, obtaining this way a spanning tree $T$ with leaf set $U \cup \set{w}$.  Every leaf of $T$ that is not in~$S$ is universal, so we can use the procedure we have defined in \cref{lem:join_characterization} to successively modify the current tree (starting with $T$) in such a way that in each step an unwanted leaf of this tree becomes an internal vertex and each vertex of~$S$ that is an internal vertex becomes a leaf of the newly constructed spanning tree. By repeating this modification, we obtain a spanning tree whose leaf set is $S$. Thus, $\widehat{G}_{k+1}$ has property $\Pleaf{k+1}$, and $\card{V(\widehat{G}_{k+1})} =10k$.
\end{proof}

\noindent \textbf{Remark.} Using (i) we have proved that,
for $H=H(M_{2k})$, the graph $G_{k+1} \coloneqq  H\join K_k$ has property $\Pleaf{k+1}$ but not $\Pleaf{k}$. However, in this proof we used only the fact that $\lambda(H)= k+1$ and $H$ has the  property that any vertex in  $H$ is a leaf of a spanning tree of $H$ with $k+1$ leaves.

Thus, the implication (i) $\Rightarrow$ (ii) holds for more general graphs $H$, not only for $H=H(M_{2k})$.  Moreover, the converse also holds. That is, the following more general result holds.

 \begin{proposition}
   \label{prop:characterization}
   Let $k \geq 2$, and let $H$ be a connected graph with at least four vertices and let $G \coloneqq H \join K_{k}$.
   Then $G$ has property $\Pleaf{k+1}$ but not property $\Pleaf{k}$ if and only if $\lambda(H) = k+1$ and every vertex in~$H$ is a leaf of some spanning tree of $H$ with $k+1$ leaves.
\end{proposition}

\begin{proof}
As we have mentioned above, when $H$ is such that  $\lambda(H) = k+1$ and every vertex in~$H$ is a leaf of some spanning tree of $H$ with $k+1$ leaves, then $G$ has property $\Pleaf{k+1}$ but not property $\Pleaf{k}$. (It corresponds to the previous proof that (i) implies (ii).)
  
For the converse, suppose $G \coloneqq H \join K_{k}$  has property $\Pleaf{k+1}$ but not $\Pleaf{k}$. We first show that $\lambda(H) = k+1$.  For that, let  $U$ be the vertex set of $K_{k}$. Fix a vertex $w \in V(H)$, and let $T$ be a spanning tree of $G$ with $L(T) = U \cup \set{w}$.
Let $R$ be the spanning tree of $H$ obtained by deleting $U$ from $T$. Then $R$ is a spanning tree of $H$ with at most  $k+1$ leaves,
one of which is the vertex $w$ that we fixed.
Since $G$ does not have property $\Pleaf{k}$, by \cref{lem:join_characterization}, we have that $\lambda(H) > k $, that is, $\lambda(H) \geq k+1$. Since $R$ is a spanning tree of $H$
with at most $k+1$ leaves, we conclude that $R$ has $k+1$ leaves and $\lambda(H) = k+1$. As $w$ is an arbitrary vertex of $H$, this  shows that every vertex in $H$ is a leaf of some spanning tree of $H$ with $k+1$ leaves. This concludes the proof. 
\end{proof}


Proposition~\ref{prop:characterization}  gives a characterization of the graphs $H$ for which the graphs $G$ of the form $G \coloneqq H \join K_{k}$ have property $\Pleaf{k+1}$ but not $\Pleaf{k}$.

By Proposition~\ref{prop:GeneralizedMoon}, the graphs $H = H(M_{2k})$ for $k\geq 2$ have the property that $\lambda(H) = k+1$ and every vertex in~$H$ is a leaf of some spanning tree of $H$ with~$k+1$ leaves. These graphs  give rise to the smallest graphs of the form
$\widehat{G}_{k+1} \coloneqq H \join K_{k}$ proved here to have property $\Pleaf{k+1}$ but not $\Pleaf{k}$.  Considering these results, we may state the following result.

\begin{corollary}
    \label{cor:order_20}
   The graph  $\widehat{G}_{3}$ has order $20$. The smallest graph with property $\Pleaf{3}$ but not $\Pleaf{2}$ has order at most~$20$. For $k\geq 3$, the smallest graph with property $\Pleaf{k+1}$ but not $\Pleaf{k}$ has order at most~$10k$.
\end{corollary}

\end{document}